\documentclass[11pt,reqno]{amsart}
\usepackage{amssymb}
\usepackage{amsmath}
\usepackage{enumitem} % to be able to resume enumerate

\usepackage[dvipsnames]{xcolor}

\usepackage{stmaryrd}

\usepackage{palatino}%This package changes the style of the text could be: times etc...

\usepackage[%pdftex,
            breaklinks=true,
            pdftitle={},
            pdfauthor={}]{hyperref}
\usepackage{color}
\definecolor{tocolor}{rgb}{.1,.1,.5}
\definecolor{urlcolor}{rgb}{.2,.2,.6}
\definecolor{linkcolor}{rgb}{.0,.3,.7}
\definecolor{citecolor}{rgb}{.7,.1,.3}
\hypersetup{colorlinks=true, urlcolor=urlcolor, linkcolor=linkcolor, citecolor=citecolor}

\input xy
\xyoption{all}

\newtheorem{theorem}{Theorem}[section]
\newtheorem{lemma}[theorem]{Lemma}
\newtheorem{proposition}[theorem]{Proposition}

\theoremstyle{definition}

\newtheorem{remark}[theorem]{Remark}

\numberwithin{equation}{section}

\DeclareMathOperator{\rk}{rk \,}          %Rank%
\DeclareMathOperator{\Pic}{Pic}           %Picard%
\DeclareMathOperator{\coker}{coker\,}
\DeclareMathOperator{\End}{End\,}           %End%
\newcommand{\Id}{\,\mathrm{Id}}             %Identity%
\DeclareMathOperator{\tr}{Tr\,}             %Trace Tr%
\DeclareMathOperator{\GL}{GL}

\DeclareMathOperator{\supp}{Supp\,}

\begin{document}

\baselineskip=15pt

\title[Torelli theorem for Framed Higgs bundles]{A Torelli theorem for the moduli space of framed Higgs bundles}

\author{Sudarshan Gurjar}

\address{Department of Mathematics\\
Indian Institute of Technology Bombay\\
Mumbai 400 076\\
India}

\email{sgurjar@math.iitb.ac.in}

\author{Marina Logares}

\address{Departamento de Álgebra, Geometría y Topología\\
 Instituto de Matemática Interdisciplinar (IMI)\\
Facultad de Ciencias Matemáticas\\
Universidad Complutense de Madrid\\
Plaza de las Ciencias, 3\\
28040 Madrid\\
Spain}

\email{mlogares@ucm.es}

\subjclass[2020]{Primary 14H60, Secondary 14D20, 14C34}
\keywords{Framed Higgs bundles, Torelli theorem, Hitchin map}

\newcommand{\norm}[1]{\lVert#1\rVert} %norma%

\newcommand{\lto}{\longrightarrow}
\newcommand{\hra}{\hookrightarrow}

\newcommand{\suchthat}{\;\;|\;\;}
\newcommand{\dbar}{\overline{\partial}}

\newcommand{\cC}{\mathcal{C}}
\newcommand{\cD}{\mathcal{D}}
\newcommand{\cE}{\mathcal{E}}
\newcommand{\cF}{\mathcal{F}}
\newcommand{\cG}{\mathcal{G}} %Gauge group%
\newcommand{\cI}{\mathcal{I}}
\newcommand{\cJ}{\mathcal{J}}
\newcommand{\cO}{\mathcal{O}} %Holomorphic functions sheaf%
\newcommand{\cM}{\mathcal{M}} %Moduli space% %moduli of parabolic bundles% %moduli of U(p,q) bundles%
\newcommand{\cN}{\mathcal{N}} %Space of minimal points of the Morse function%
\newcommand{\cP}{\mathcal{P}} %Moduli of K(D) pairs%
\newcommand{\cS}{\mathcal{S}} %Moduli of solutions of Hitchin's equations, contructed by Konno%
\newcommand{\cU}{\mathcal{U}} %Moduli of stable U(p,q) parabolic Higgs bundles%
\newcommand{\cX}{\mathcal{X}}
\newcommand{\cT}{\mathcal{T}}
\newcommand{\cV}{\mathcal{V}}
\newcommand{\cB}{\mathcal{B}}
\newcommand{\cR}{\mathcal{R}}
\newcommand{\cH}{\mathcal{H}}
\newcommand{\cL}{\mathcal{L}}
\newcommand{\cQ}{\mathcal{Q}}

\newcommand{\cHom}{\mathcal{H}om}   % sheaf of homomorphisms over the stack

\newcommand{\mM}{\mathscr{M}} %Meromorphic function sheaf%
\newcommand{\mX}{\mathscr{X}} %Deligne-Mumford stack%
\newcommand{\mD}{\mathscr{D}} %Deligne-Mumford divisor%
\newcommand{\mZ}{\mathscr{Z}}
\newcommand{\mT}{\mathscr{T}}
\newcommand{\mS}{\mathscr{S}}

\newcommand{\ext}{\mathrm{ext}} % an extension%

\newcommand{\G}{\Gamma}         %group%

\newcommand{\CC}{\mathbb{C}} %Complex numbers%
\newcommand{\EE}{\mathbb{E}}
\newcommand{\GG}{\mathbb{G}}
\newcommand{\HH}{\mathbb{H}} %Hypercohomology, quaternions..%
\newcommand{\LL}{\mathbb{L}}
\newcommand{\PP}{\mathbb{P}} %projective space%
\newcommand{\QQ}{\mathbb{Q}} %Rational numbers%

\newcommand{\RR}{\mathbb{R}} %Real numbers%
\newcommand{\NN}{\mathbb{N}}
\newcommand{\ZZ}{\mathbb{Z}} %Integer numbers%

\renewcommand{\lg}{\mathfrak{g}} %Lie algebra of G%
\newcommand{\lh}{\mathfrak{h}} %Lie algebra of H%
\newcommand{\lu}{\mathfrak{u}} %Lie algebra of U%
\newcommand{\la}{\mathfrak{a}} %Lie algebra of A%
\newcommand{\lb}{\mathfrak{b}} %Lie algebra of B%
\newcommand{\lm}{\mathfrak{m}} %Lie algebra of M%
\newcommand{\lgl}{\mathfrak{gl}} %Lie algebra of GL%
\newcommand{\too}{\longrightarrow}
\newcommand{\imat}{\sqrt{-1}} %i%

\begin{abstract}
Let \(X\) be a smooth complex projective curve of genus at least two and let \(D\) be a non-zero reduced effective divisor on \(X\). We prove that, in any degree, the moduli space of stable \(K_X(D)\)-twisted Higgs bundles of rank \(r\geq2\) framed along \(D\) determines \(r\) and the pair \((X,D)\). We describe the affinisation in terms of the Hitchin map, the framed residues and the group of principal divisors supported on \(D\).
\end{abstract}

\maketitle

\section{Introduction}

Let \(X\) be a smooth irreducible complex projective curve of genus \(g\geq 2\). Let \(D=x_1+\cdots+x_n\), where \(n\geq 1\) and the points \(x_i\) are distinct. We denote the canonical line bundle of \(X\) by \(K_X\).

A framed Higgs bundle on \((X,D)\) is a triple \((E,\delta,\theta)\), where \(E\) is a vector bundle of rank \(r\geq2\) and degree \(d\) on \(X\),
\[
 \delta\colon E|_D\xrightarrow{\sim}\cO_D^{\oplus r},\qquad
 \theta\in H^0(X,\End(E)\otimes K_X(D)).
\]
We denote by \(\delta_i\colon E_{x_i}\xrightarrow{\sim}\CC^r\) the restriction of \(\delta\) to \(x_i\). Following \cite[\S2]{BLP}, we say that the triple is stable (resp. semistable) if
\[
                   \frac{\deg E'}{\rk E'}<\frac dr
                   \qquad\Bigl(\text{resp. }\leq\frac dr\Bigr)
\]
for every non-zero proper subbundle \(E'\subset E\) with
\(\theta(E')\subset E'\otimes K_X(D)\).

Let \(\cM_X^{\mathrm{fr}}(D,r,d)\) denote the moduli space of stable triples \((E,\delta,\theta)\) of rank \(r\) and degree \(d\). Both the framing and the determinant of \(E\) are allowed to vary.

\begin{theorem}\label{main}
Let \((X,D)\) and \((X',D')\) be as above. Let \(r,r'\geq 2\) and \(d,d'\in\ZZ\). Suppose that there is an isomorphism of algebraic varieties
\[
             \cM_X^{\mathrm{fr}}(D,r,d)\xrightarrow{\sim}\cM_{X'}^{\mathrm{fr}}(D',r',d').
\]
Then \(r=r'\) and there is an isomorphism \(f\colon X\to X'\) such that \(f(D)=D'\).
\end{theorem}

In particular, \(g=g'\) and \(\deg D=\deg D'\).

The degree of \(E\) cannot be recovered, since tensoring with a line bundle of degree one framed along \(D\) identifies \(\cM_X^{\mathrm{fr}}(D,r,d)\) with \(\cM_X^{\mathrm{fr}}(D,r,d+r)\).

Torelli theorems for Hitchin pairs and for parabolic Higgs bundles were proved in \cite{BGL} and \cite{BGoL}, respectively. For the framed bundles considered in \cite{BGM1}, the framing is a non-zero homomorphism and stability depends on a parameter. Here stability is that of the underlying Higgs pair.

As in \cite[\S4.1]{BGoL}, we consider the regular functions on the moduli space. In the framed case, they do not all come from the Hitchin map. The entries of the residues of \(\theta\) in the given framings are also regular functions, and together with the Hitchin map they define a morphism \(F\) to an affine space \(\cB\). Moreover, every principal divisor supported on \(D\) gives an invertible regular function. We prove in Theorem \ref{aff} that the affinisation of the moduli space is isomorphic to \(\cB\times(\CC^*)^s\), where \(s\) is the rank of the group of principal divisors supported on \(D\).

Let \(\Delta\subset\cB\) be the locus of singular spectral curves. By Proposition \ref{critical}, the closure of the set of critical values of the affinisation morphism is \(\Delta\times(\CC^*)^s\). Projecting the singular point of a general singular spectral curve to \(X\) defines a rational map \(\gamma\colon\Delta\times(\CC^*)^s\dashrightarrow X\). Every rational map from \(\Delta\times(\CC^*)^s\) to a smooth projective curve of positive genus factors uniquely through \(\gamma\). This property determines \(X\) up to isomorphism. The points of \(D\) are those over which the normalisation of the closure of the graph of this map has singular fibres.

\section{The Hitchin map and the residues}

\begin{proposition}\label{fine}
The functor of isomorphism classes of families of semistable framed Higgs bundles of rank \(r\) and degree \(d\) on \((X,D)\) is represented by a quasi-projective scheme. In particular, \(\cM_X^{\mathrm{fr}}(D,r,d)\) is a fine moduli space.
\end{proposition}

\begin{proof} It follows from \cite[Theorem 4.10 and the subsequent remark]{Si}.
\end{proof}

The moduli space of semistable framed Higgs bundles is smooth and
irreducible \cite[\S2]{BLP}. Irreducibility also follows from
\cite[Proposition~2.9(b)]{MS}, since \(\deg K_X(D)>2g-2\) and forgetting the framing gives a \(\GL_r(\CC)^n\)-torsor over the stack of semistable \(K_X(D)\)-twisted Higgs bundles. The spectral construction below shows that the stable locus is non-empty. Being open in an irreducible variety, it is dense.
By \cite[Proposition~2.11]{BLP},
\begin{equation}\label{moddim}
                     \dim\cM_X^{\mathrm{fr}}(D,r,d)=2r^2(g-1+n).
\end{equation}

Let \(z\) be a local coordinate centred at \(x_i\). The residue of a local section \(f(z)\,dz/z\) of \(K_X(D)\) is \(f(0)\).
This gives a canonical identification \(K_X(D)|_{x_i}\simeq\CC\).
Consider the residue map
\[
\begin{aligned}
\text{Res}\colon H^0(X,K_X(D))&\longrightarrow\CC^n\\
\omega&\longmapsto
(\text{Res}_{x_1}\,\omega,\ldots,\text{Res}_{x_n}\,\omega).
\end{aligned}
\]
Since \(D\) is reduced, the kernel of \(\text{Res}\) is \(H^0(X,K_X)\). By Riemann--Roch, \(h^0(X,K_X(D))=g-1+n\), so the image has dimension \(n-1\). The residue theorem therefore gives
\begin{equation}\label{resimage}
 \text{Im}(\text{Res})=
 \Bigl\{(b_1,\ldots,b_n)\in\CC^n\ \Big|\ \sum_{i=1}^n b_i=0\Bigr\}.
\end{equation}

For a triple \((E,\delta,\theta)\), define the framed residues by
\begin{equation}\label{res}
 A_i=\delta_i(\text{Res}_{x_i}\,\theta)\delta_i^{-1}
                  \in\mathfrak{gl}_r(\CC).
\end{equation}

Proposition \ref{fine} gives a universal framed Higgs bundle \((\cE,\delta^{\mathrm{univ}},\theta^{\mathrm{univ}})\) on \(X\times\cM_X^{\mathrm{fr}}(D,r,d)\). The residue of \(\theta^{\mathrm{univ}}\) along \(\{x_i\}\times\cM_X^{\mathrm{fr}}(D,r,d)\) is an endomorphism of the restriction of \(\cE\) to this subvariety.
The framing \(\delta^{\mathrm{univ}}\) identifies this restriction with the trivial bundle of rank \(r\). In this frame the residue is represented by the matrix \(A_i\), whose entries are regular functions on the moduli space.

Write
\begin{equation}\label{poly}
 P_a(\lambda)=\det(\lambda\Id_E-\theta)
             =\lambda^r+\sum_{j=1}^r a_j\lambda^{r-j},
 \qquad a_j\in H^0(X,K_X^j(jD)).
\end{equation}
For \(y\in X\), after choosing a trivialisation of \(K_X(D)|_y\), we write
\[
 P_a(y,T)=T^r+\sum_{j=1}^r a_j(y)T^{r-j}\in\CC[T].
\]
At \(x_i\) we always use the trivialisation given by the residue, so \(P_a(x_i,T)=\det(T\Id-A_i)\). For a matrix \(B\), write
\[
             \det(T\Id-B)=T^r+c_1(B)T^{r-1}+\cdots+c_r(B).
\]
Comparing coefficients gives \(a_j(x_i)=c_j(A_i)\). Writing \(a=(a_1,\ldots,a_r)\) and \(A=(A_1,\ldots,A_n)\), we obtain
\begin{equation}\label{F}
 F\colon\cM_X^{\mathrm{fr}}(D,r,d)\longrightarrow\cB,\qquad
                   (E,\delta,\theta)\longmapsto(a,A),
\end{equation}
where \(\cB\) is the subvariety of \(\bigl(\bigoplus_{j=1}^r H^0(X,K_X^j(jD))\bigr)\times\mathfrak{gl}_r(\CC)^n\)
defined by
\[
              a_j(x_i)=c_j(A_i),\qquad 1\leq i\leq n,\quad 1\leq j\leq r .
\]

For \(j\geq2\), evaluation along \(D\) is surjective since \(H^1(X,K_X^j((j-1)D))=0\). For \(j=1\), evaluation along \(D\) is the residue map, whose image is given by \eqref{resimage}. Choose a linear right inverse \(\sigma_j\) on the image of each evaluation map. Subtracting the chosen lifts of the prescribed values, we write
\[
 a_j^0=a_j-\sigma_j\bigl(c_j(A_1),\ldots,c_j(A_n)\bigr).
\]
Since \(c_1(A_i)=-\tr A_i\), the map \((a,A)\mapsto(a^0,A)\)
gives an isomorphism
\begin{equation}\label{split}
 \cB\simeq\Bigl(\bigoplus_{j=1}^r H^0(X,K_X^j((j-1)D))\Bigr)\times
 \Bigl\{A\in\mathfrak{gl}_r(\CC)^n\ \Big|\ \sum_{i=1}^n\tr A_i=0\Bigr\}.
\end{equation}

In particular, \(\cB\) is an affine space. By Riemann--Roch,
\begin{equation}\label{dim}
 N:=\dim\cB=r^2(g-1+n)+\frac{nr(r-1)}2 .
\end{equation}

The spectral curve \(\pi\colon\Sigma_a\to X\) is given by \(P_a(\lambda)=0\) in the total space of \(K_X(D)\), where \(\lambda\) is the tautological section. In a local trivialisation, the equation is monic in the fibre coordinate \(\lambda\), so \(1,\lambda,\ldots,\lambda^{r-1}\) form a local basis of \(\pi_*\cO_{\Sigma_a}\) over \(\cO_X\). This gives
\begin{equation}\label{direct}
                \pi_*\cO_{\Sigma_a}=\bigoplus_{j=0}^{r-1}K_X^{-j}(-jD).
\end{equation}
It follows that \(H^0(\Sigma_a,\cO_{\Sigma_a})=\CC\). As in \cite[Remark~3.2]{BNR}, we apply Riemann--Roch to the summands in \eqref{direct} to obtain the arithmetic genus
\begin{equation}\label{genus}
 p_a(\Sigma_a)=1-\chi(\cO_{\Sigma_a})=1+r(g-1)+\binom r2(2g-2+n).
\end{equation}

Suppose that \(\Sigma_a\) is integral. By \cite[Proposition~3.6]{BNR}, pairs \((E,\theta)\) with characteristic polynomial \(P_a\) correspond to torsion-free sheaves \(L\) of rank one on \(\Sigma_a\). We have \(E=\pi_*L\) and \(\theta\) is induced by multiplication by \(\lambda\). The pair is stable, since a non-zero proper \(\theta\)-invariant
subbundle would give a non-trivial factorisation of \(P_a\) over the function field of \(X\), contradicting the integrality of \(\Sigma_a\). We define the degree of such a sheaf \(L\) by
\(\deg L:=\chi(L)-\chi(\cO_{\Sigma_a})\). Since \(\pi\) is finite, \(\chi(L)=\chi(\pi_*L)=\chi(E)\). Using \eqref{genus} we obtain
\begin{equation}\label{degree}
         \deg E=d\quad\Longleftrightarrow\quad
                      \deg L=d+\binom r2(2g-2+n).
\end{equation}

Recall that a matrix \(B\in\mathfrak{gl}_r(\CC)\) is cyclic if there exists a vector \(v\) such that \(v,Bv,\ldots,B^{r-1}v\) form a basis of \(\CC^r\). In this basis \(B\) is the companion matrix
of its characteristic polynomial. 

If \(L\) is locally free in a neighbourhood of \(\pi^{-1}(x_i)\), its restriction to the finite scheme \(\pi^{-1}(x_i)\) is trivial. Hence
\begin{equation}\label{cyclic}
 E_{x_i}=H^0(\pi^{-1}(x_i),L|_{\pi^{-1}(x_i)})
           \simeq\CC[T]/(P_a(x_i,T)),
\end{equation}
where \(T\) acts as \(\text{Res}_{x_i}\,\theta\). The class of \(1\) is a cyclic vector, so  \(\text{Res}_{x_i}\,\theta\) is cyclic (cf. \cite[(1.12)]{Bea}).

\begin{lemma}\label{image}
There is a closed subset \(Z\subset\cB\) of codimension at least three such that for every \(b=(a,A)\in\cB\setminus Z\) the curve \(\Sigma_a\) is integral and all the \(A_i\) are cyclic. For each such \(b\), the fibre \(F^{-1}(b)\) contains a point corresponding to a spectral line bundle. Moreover, \(F\) is smooth at every point corresponding to a line bundle on an integral spectral curve.
\end{lemma}

\begin{proof}
A matrix \(B\) fails to be cyclic precisely when \(\rk(B-u\Id)\leq r-2\) for some \(u\in\CC\). For fixed \(u\), the locus of such matrices has codimension four. Allowing \(u\) to vary gives a locus of codimension at least three. Since adding a scalar matrix preserves cyclicity, \eqref{split} gives the same bound for the locus in \(\cB\) where \(A_i\) is not cyclic, for each \(i\).

The spectral cover is finite and flat. If \(\Sigma_a\) is reducible or non-reduced, \(P_a\) factors over the function field of \(X\) into monic polynomials of degrees \(k\) and \(r-k\), with \(0<k<r\). Their coefficients extend over \(X\), since locally they are integral over the local rings of the smooth curve \(X\). By Riemann--Roch the space of monic spectral polynomials of degree \(k\) has dimension
\[
 h(k)=\sum_{j=1}^k h^0(X,K_X^j(jD))=k^2(g-1)+\frac{nk(k+1)}2 .
\]
Hence the closure of the set of products \(P_1P_2\), where \(P_1\) and \(P_2\) are monic spectral polynomials of degrees \(k\) and \(r-k\), respectively, has codimension at least
\[
              h(r)-h(k)-h(r-k)=k(r-k)(2g-2+n)\geq3 .
\]

For a fixed characteristic polynomial, the cyclic matrices form a single dense conjugacy class of dimension \(r^2-r\) \cite[(1.11)]{Bea}. Indeed, a cyclic matrix has one Jordan block for each eigenvalue and its centraliser consists of the polynomials in it. Each block can be split by letting some superdiagonal entries tend to
zero, which proves density. It follows that the projection \((a,A)\mapsto a\) is surjective and all its fibres have dimension \(n(r^2-r)\). The same codimension estimate therefore holds in \(\cB\).

Let \(Z\) be the union of the closures of the exceptional loci above. For \(b=(a,A)\notin Z\), take a line bundle \(L\) on \(\Sigma_a\) of the degree specified in \eqref{degree}, and let \((E,\theta)\) be the corresponding pair. By \eqref{cyclic}, \(\text{Res}_{x_i}\,\theta\) is cyclic with characteristic polynomial \(P_a(x_i,T)\). The matrix \(A_i\) is also cyclic with the same characteristic polynomial, so both are conjugate to the same companion matrix. Choosing \(\delta_i\) such that \(\delta_i(\text{Res}_{x_i}\,\theta)\delta_i^{-1}=A_i\) for each \(i\) gives a point of \(F^{-1}(b)\).

Now let \(\xi=(E,\delta,\theta)\) be any point whose spectral sheaf is a line bundle on an integral curve \(\Sigma_a\). Given a tangent vector \((\dot a,\dot A)\) at \(F(\xi)=(a,A)\), the spectral curve defined by \(a+\epsilon\dot a\) is flat over \(\CC[\epsilon]/(\epsilon^2)\) since its equation is monic in \(\lambda\). The line bundle lifts to this curve because \(H^2(\Sigma_a,\cO_{\Sigma_a})=0\) \cite[Tag 0C6R]{SP}. Its direct image gives a first-order deformation of the Higgs pair. Locally on \(X\), trivialise \(K_X(D)\) and choose a generator \(e\) of the lifted line bundle over the finite spectral algebra. In the basis \(e,\lambda e,\ldots,\lambda^{r-1}e\), multiplication by \(\lambda\) is represented by the companion matrix of \(P_{a+\epsilon\dot a}\).

By \eqref{cyclic} we may choose a cyclic vector \(v_i\) for each \(A_i\). Let \(R_i\) be the deformed residue at \(x_i\) and lift \(\delta_i^{-1}v_i\) to a vector \(\widetilde v_i\) in the deformed fibre.
Define the lifted framing by
\[
       R_i^j \widetilde v_i\longmapsto (A_i+\epsilon\dot A_i)^j v_i,
                         \qquad 0\leq j<r .
\]
The vectors on each side reduce to a basis modulo \(\epsilon\). The equations of \(\cB\) give the same characteristic polynomial for \(R_i\) and \(A_i+\epsilon\dot A_i\). By Cayley--Hamilton the lifted framing intertwines them. Thus \(dF_\xi\) is surjective. As source and target are smooth, \(F\) is smooth at~\(\xi\).
\end{proof}

\section{Regular functions on the moduli space}

We identify the group of principal divisors supported on \(D\) with
\begin{equation}\label{lattice}
 \Lambda_D=\left\{m\in\ZZ^n\ \Big|\
           \cO_X\Bigl(\sum_{i=1}^n m_i x_i\Bigr)\simeq\cO_X\right\}.
\end{equation}
Thus \(s=\rk\Lambda_D\). 

This group records the integral relations among the classes \([x_i-x_1]\) in \(\Pic^0(X)\).
Indeed, \(\sum_{i=1}^{n} m_i=0\) for every \(m\in\Lambda_D\), so
\[
             \sum_{i=1}^n m_i x_i=\sum_{i=2}^n m_i(x_i-x_1).
\]
For \(n\geq2\), let \(X_D\) be the singular curve obtained from \(X\) by identifying \(x_1,\ldots,x_n\) to a single point \(x_0\). The normalisation map \(\nu\colon X\to X_D\) is an isomorphism away from \(x_0\). For each open neighbourhood \(V\) of \(x_0\), the regular functions on \(V\) are given by
\[
 \cO_{X_D}(V)=
 \{f\in\cO_X(\nu^{-1}(V))\mid f(x_1)=\cdots=f(x_n)\}.
\]
Parameswaran and Shastri \cite[Theorem~6.7]{PS} show that the generalised Jacobian \(\Pic^0(X_D)\) is anti-affine, i.e. its only regular functions are constants, if and only if \(\Lambda_D=0\).

On a spectral curve unramified over \(D\), pulling back a principal divisor supported on \(D\) gives a relation among the points over \(D\). The following lemma shows that for a very general spectral curve these are all the relations. Here and below, very general means outside a countable union of proper closed subsets.

\begin{lemma}\label{relations}
For very general \(a\in\bigoplus_{j=1}^r H^0(X,K_X^j(jD))\), the curve
\(\Sigma_a\) is smooth and unramified over \(D\). Write
\(\pi^{-1}(x_i)=\{p_{i1},\ldots,p_{ir}\}\).
For integers \(k_{ij}\), we have
\[
 \cO_{\Sigma_a}\Bigl(\sum_{i=1}^{n}\sum_{j=1}^{r} k_{ij}p_{ij}\Bigr)\simeq\cO_{\Sigma_a}
 \quad\Longleftrightarrow\quad
 \begin{gathered}
 k_{i1}=\cdots=k_{ir}=m_i\ \text{ for every }i,\\
                       (m_1,\ldots,m_n)\in\Lambda_D .
 \end{gathered}
\]
\end{lemma}

\begin{proof}
Consider the family of smooth spectral curves parametrised by
\[
 S=\left\{(a,(u_{ij}))\ \Big|\
 \Sigma_a\text{ is smooth},\quad
 P_a(x_i,T)=\prod_{j=1}^r(T-u_{ij})\ \text{ for every }i\right\}.
\]
We allow roots to coincide. As in \eqref{split}, specifying the roots fixes the values of the coefficients at each \(x_i\). The only constraint comes from the residue theorem applied to \(a_1\). Hence \(S\) is an open subset of
\[
 \Bigl(\bigoplus_{j=1}^r H^0(X,K_X^j((j-1)D))\Bigr)\times
 \Bigl\{(u_{ij})\in\CC^{nr}\ \Big|\ \sum_{i=1}^{n}\sum_{j=1}^{r}u_{ij}=0\Bigr\}.
\]
The roots can be permuted independently at each \(x_i\). Each labelled root defines a section of the family over \(S\), given by \(s=(a,(u_{ij}))\mapsto p_{ij}(s)=(x_i,u_{ij})\in\Sigma_a\).

There is a point of \(S\) at which all the \(u_{ij}\) vanish. As in \cite[proof of Lemma~4.1]{BGoL}, we take
\(P_a(\lambda)=\lambda^r+a_r\) for a general section \(a_r\) of \(K_X^r((r-1)D)\). This line bundle is globally generated since its degree is \(r(2g-2)+(r-1)n\geq2g\). We may choose \(a_r\) so that all its zeros are simple and lie outside \(D\). Viewed as a section of \(K_X^r(rD)\), it acquires a simple zero at each \(x_i\). The resulting spectral curve is smooth, including at the points over \(D\). Taking instead a general section of \(K_X^r(rD)\) gives a smooth curve unramified over \(D\). As a non-empty open subset of an affine space, \(S\) is irreducible.

Fix integers \(k_{ij}\). For \(\sum_{i=1}^n\sum_{j=1}^r k_{ij}p_{ij}\) to be principal we must have \(\sum_{i=1}^n\sum_{j=1}^r k_{ij}=0\). Under this assumption the locus in \(S\) where the divisor is principal is closed, being the zero locus of a section of the relative Jacobian. Suppose that it is all of \(S\) and that \(k_{ij}\ne k_{i\ell}\) for some \(i,j,\ell\). Interchanging the two roots \(u_{ij}\) and \(u_{i\ell}\) at \(x_i\) alone gives a second relation on the same curve. Subtracting gives
\[
                   (k_{ij}-k_{i\ell})[p_{ij}-p_{i\ell}]=0 .
\]
The section \([p_{ij}-p_{i\ell}]\) therefore takes values in the finite \'etale group scheme of \(|k_{ij}-k_{i\ell}|\)-torsion points of the relative Jacobian. Since the diagonal of a finite \'etale morphism is open and closed, so is the locus where this section agrees with the zero section. They agree where all the \(u_{ij}\) vanish, hence throughout \(S\) by connectedness. On a curve where \(p_{ij}\ne p_{i\ell}\) this gives a function of degree one, which is impossible since \(\Sigma_a\) has positive genus by \eqref{genus}.

The map forgetting the labels is finite and surjective over the locus of smooth spectral curves. Since \(S\) is irreducible, the image of each of the proper closed subsets above is closed and has strictly smaller dimension than this locus. Outside the union of these countably many images, the coefficients of every relation are constant on each fibre of \(\pi\)
over \(D\).

Finally, when \(\pi\) is unramified over \(D\),
\[
 \sum_{i=1}^{n}\sum_{j=1}^{r}m_i p_{ij}
             =\pi^*\Bigl(\sum_{i=1}^{n} m_i x_i\Bigr).
\]

For a line bundle \(\eta\) of degree zero on \(X\), the projection formula and \eqref{direct} give
\[
 H^0(\Sigma_a,\pi^*\eta)=\bigoplus_{j=0}^{r-1}
 H^0(X,\eta\otimes K_X^{-j}(-jD))=H^0(X,\eta).
\]

Thus \(\pi^*\colon\Pic^0(X)\to\Pic^0(\Sigma_a)\) is injective (cf. \cite[Remark~3.10]{BNR}). Applying this to \(\eta=\cO_X\bigl(\sum_{i=1}^n m_i x_i\bigr)\), which has degree zero since \(r\sum_i m_i=\sum_{i,j}k_{ij}=0\), proves the lemma.
\end{proof}

Consider the action of \((\CC^*)^n\) on \(\cM_X^{\mathrm{fr}}(D,r,d)\) given by \(\delta_i\mapsto\lambda_i\delta_i\). The diagonal acts trivially, since a common scalar acts by an automorphism of \(E\).
A function \(f\) has weight \(w\in\ZZ^n\) if
\[
 f(E,(\lambda_i\delta_i),\theta)
                =\Bigl(\prod_{i=1}^{n}\lambda_i^{w_i}\Bigr)f(E,\delta,\theta).
\]

Since the action is algebraic, every regular function is a finite sum of regular functions of distinct weights. 

We shall use the following observation in the next two lemmas. Let \(C\) be a smooth connected projective curve, \(J=\Pic^e(C)\) and \(\cP\) a Poincar\'e bundle on \(C\times J\). Write
\(\cP_q=\cP|_{\{q\}\times J}\). For points \(q_1,\ldots,q_h\) of \(C\) and integers \(k_1,\ldots,k_h\) with \(\sum_{\ell=1}^h k_\ell=0\), we have
\begin{equation}\label{poincare}
 \bigotimes_{\ell=1}^h\cP_{q_\ell}^{\otimes k_\ell}\simeq\cO_J
 \quad\Longleftrightarrow\quad
 \cO_C\Bigl(\sum_{\ell=1}^h k_\ell q_\ell\Bigr)\simeq\cO_C .
\end{equation}
Indeed, the tensor product on the left lies in \(\Pic^0(J)\), since the \(\cP_q\) are algebraically equivalent. Fix \(L_0\in\Pic^{e-1}(C)\). The map \(\iota\colon C\to J\), \(v\mapsto L_0(v)\), is a translate of the Abel--Jacobi map, so by autoduality of the Jacobian,
\[
                 \iota^*\colon\Pic^0(J)\longrightarrow\Pic^0(C)
\]
is an isomorphism. On \(C\times C\) we have \((\Id_C\times\iota)^*\cP\simeq
\text{pr}_1^*L_0\otimes\cO_{C\times C}(\Delta_C)\otimes\text{pr}_2^*B\) for some line bundle \(B\) on \(C\), where \(\Delta_C\) is the diagonal. Hence \(\iota^*\cP_q\simeq\cO_C(q)\otimes B\). The powers of \(B\) cancel, proving \eqref{poincare}. Moreover, a non-trivial line bundle in \(\Pic^0(J)\) has no non-zero sections, since a non-zero effective divisor cannot be numerically trivial.

\begin{lemma}\label{weights}
If a non-zero regular function \(f\) on \(\cM_X^{\mathrm{fr}}(D,r,d)\) has weight \(w\), then \(w=rm\) for some \(m\in\Lambda_D\). Every regular function of weight zero is constant on a very general fibre of \(F\).
\end{lemma}

\begin{proof}
Take \(b=(a,A)\in\cB\) with \(a\) as in Lemma~\ref{relations}. Since \(\pi\) is unramified over \(D\), each \(A_i\) has \(r\) distinct eigenvalues and its eigenspaces are one-dimensional. We adapt the spectral correspondence of \cite[\S5]{BLP} and \cite[Proposition 3.8]{LL} to fixed residue matrices \(A_i\) and
arbitrary degree. For each spectral line bundle \(L\) of the degree specified in \eqref{degree},
the framing \(\delta_i\) identifies the summands of
\[
                        E_{x_i}=\bigoplus_{j=1}^r L_{p_{ij}}
\]
with the corresponding eigenspaces of \(A_i\). Choosing a basis of each eigenspace, we obtain isomorphisms
\(\beta_{ij}\colon L_{p_{ij}}\to\CC\).

Put \(C=\Sigma_a\) and let \(e\) be the degree in \eqref{degree}. Over \(J=\Pic^e(C)\), take the fibre product \(Y\) of the line bundles \(\cP_{p_{ij}}^\vee\) with their zero sections removed. The Poincar\'e bundle with the tautological framings \(\beta_{ij}\) gives a morphism \(Y\to F^{-1}(b)\) which is surjective on closed points. Expanding in Laurent monomials along the fibres of \(Y\to J\) as in \cite[proof of Theorem 6.7]{PS}, we obtain
\[
 H^0(Y,\cO_Y)=
 \bigoplus_{(k_{ij})\in\ZZ^{nr}}
 H^0\Bigl(J,\bigotimes_{i=1}^n\bigotimes_{j=1}^r
                 \cP_{p_{ij}}^{\otimes k_{ij}}\Bigr).
\]

If \(f\) has weight \(w\), each monomial in its pullback satisfies
\[
 \sum_{j=1}^r k_{ij}=w_i\quad(1\leq i\leq n),\qquad
 \sum_{i=1}^n\sum_{j=1}^r k_{ij}=\sum_{i=1}^n w_i=0 ,
\]
since \(\lambda_i\) scales all the \(\beta_{ij}\) over \(x_i\) and the diagonal acts trivially. By \eqref{poincare}, a non-zero coefficient requires \(\sum_{i=1}^n\sum_{j=1}^r k_{ij}p_{ij}\) to be principal. Lemma~\ref{relations} then gives \(k_{ij}=m_i\) for some \(m\in\Lambda_D\), and hence \(w=rm\).

If \(f\ne0\), the image of \(\{f\ne0\}\) under \(F\) contains a dense open subset of \(\cB\) by dominance and Chevalley's theorem. We can thus choose \(b\) as above with non-zero pullback of \(f\) to \(Y\). For \(w=0\) the pullback belongs to \(H^0(J,\cO_J)=\CC\) for every \(b\) as above. Since \(F^{-1}(b)\) is smooth by Lemma \ref{image}, \(f\) is constant on this fibre.
\end{proof}

\begin{lemma}\label{units}
Each \(m\in\Lambda_D\) gives an invertible regular function \(U_m\) of weight \(rm\) on \(\cM_X^{\mathrm{fr}}(D,r,d)\).
\end{lemma}

\begin{proof}
Take \(C=X\) and \(J=\Pic^d(X)\) in \eqref{poincare}. Since \(m\in\Lambda_D\), we may fix a nowhere vanishing section of \(\bigotimes_{i=1}^n\cP_{x_i}^{\otimes m_i}\) on \(J\). For a family of framed Higgs bundles over \(S\), let \(h\colon S\to J\) be the map defined by \(\det E\). We have \(\det E\simeq(\Id_X\times h)^*\cP\otimes\text{pr}_S^*B\) for a line bundle \(B\) on \(S\). Since \(\sum_{i=1}^n m_i=0\), the powers of \(B\) cancel, giving
\[
 \bigotimes_{i=1}^n(\det E_{x_i})^{\otimes m_i}
 \simeq h^*\Bigl(\bigotimes_{i=1}^n\cP_{x_i}^{\otimes m_i}\Bigr).
\]
Locally on \(S\), any two identifications of \(\det E\) with \((\Id_X\times h)^*\cP\) differ by a unit \(u\) pulled back from \(S\), since \((\text{pr}_S)_*\cO_{X\times S}=\cO_S\). As \(u^{\sum_i m_i}=1\), the displayed isomorphism is independent of these choices and is compatible with base change. Thus our section pulls back to a nowhere vanishing section on the left, independently of the framings. Applying \(\bigotimes_{i=1}^n(\det\delta_i)^{\otimes m_i}\) to it for the universal family gives the unit \(U_m\). Multiplying \(\delta_i\) by \(\lambda_i\) multiplies \(\det\delta_i\) by \(\lambda_i^r\), so \(U_m\) has weight \(rm\).
\end{proof}

Choose a basis \(m^{(1)},\ldots,m^{(s)}\) of \(\Lambda_D\) and one unit \(U_\alpha=U_{m^{(\alpha)}}\) for each basis element. For \(m=\sum_{\alpha=1}^{s} b_\alpha m^{(\alpha)}\), take \(U_m=\prod_{\alpha=1}^{s} U_\alpha^{b_\alpha}\).

\begin{samepage}
\begin{theorem}\label{aff}
The morphism
\[
 \widehat F=(F,U_1,\ldots,U_s)\colon
       \cM_X^{\mathrm{fr}}(D,r,d)\longrightarrow\cB\times(\CC^*)^s
\]
is the affinisation morphism. More precisely, pullback gives an isomorphism of \(\CC\)-algebras
\[
 \widehat F^*\colon
 \CC[\cB\times(\CC^*)^s]\xrightarrow{\sim}
               \Gamma(\cM_X^{\mathrm{fr}}(D,r,d),\cO).
\]
\end{theorem}
\end{samepage}

\begin{proof}
Every regular function is a finite sum of functions of distinct weights. By Lemma~\ref{weights}, each non-zero summand has weight \(rm\) for some \(m\in\Lambda_D\). Dividing it by \(U_m\) gives an invariant regular function by Lemma \ref{units}. It therefore suffices to show that every invariant regular function \(f\) is pulled back from \(\cB\).

Put \(U=\cB\setminus Z\), with \(Z\) as in Lemma~\ref{image}, and let \(\cM^\circ\subset F^{-1}(U)\) be the open set where \(F\) is smooth. By Lemma \ref{image}, every fibre over \(U\) meets \(\cM^\circ\). Thus the restriction \(F\colon\cM^\circ\to U\) is smooth and surjective.

By Lemma \ref{weights}, the two pullbacks of \(f\) to \(\cM^\circ\times_U\cM^\circ\) agree over very general \(b\in U\). The projection of this fibre product to \(U\) is smooth, hence open, so the union of these fibres is dense. Since \(U\) is smooth, the fibre product is reduced and the two pullbacks agree everywhere. By faithfully flat descent \cite[Tag 023Q]{SP}, there is a regular function \(h\) on \(U\) such that \(f=h\circ F\) on \(\cM^\circ\). As \(\cB\) is normal and \(Z\) has codimension at least three, \(h\) extends to a regular function on \(\cB\). The equality \(f=h\circ F\) then holds on the whole moduli space by density.

It follows that every regular function on the moduli space can be written as
\[
             \sum_{m\in\Lambda_D}(h_m\circ F)U_m,
                 \qquad h_m\in\CC[\cB],
\]
where all but finitely many \(h_m\) are zero. Since each \(U_m\) is a Laurent monomial in \(U_1,\ldots,U_s\), \(\widehat F^*\) is surjective. If the sum vanishes, so does each term, as the weights \(rm\) are distinct. The invertibility of the \(U_m\) and the dominance of \(F\) then give \(h_m=0\) for all \(m\). Thus
\(\widehat F^*\) is injective. 

\end{proof}

\section{The discriminant and the marked points}

Let \(\Delta\subset\cB\) be the locus of singular spectral curves, with its reduced structure. Following Kouvidakis and Pantev \cite[\S1.2, proof of Proposition~1.2]{KP}, we consider the incidence
scheme
\[
 I=\left\{(b,q)\in\cB\times\text{Tot}(K_X(D))
   \ \Big|\ b=(a,A),\quad q\text{ is a singular point of }\Sigma_a\right\}.
\]
Write \(q=(y,u)\), where \(y\in X\) and \(u\in K_X(D)|_y\). Denote the projections to \(\cB\) and \(X\) by \(p\) and \(\rho\), respectively. In a local coordinate \(z\) at \(y\) and a trivialisation of \(K_X(D)\),
the equations of \(I\) are \begin{equation}\label{inc}  P_a(y,u)=0,\qquad
 \frac{\partial P_a}{\partial\lambda}(y,u)=0,\qquad
 \frac{\partial P_a}{\partial z}(y,u)=0 .
\end{equation}
In the third equation the fibre coordinate is kept fixed. By the chain rule these equations define the same subscheme in any local coordinate and trivialisation. The first equation is monic in \(u\), so \((p,\rho)\colon I\to\cB\times X\) is finite. Since \(X\) is projective, \(p\) is proper and \(\Delta=p(I)\) is closed.

\begin{lemma}\label{incidence}
The scheme \(I\) is irreducible and normal of dimension \(N-1\). Over \(X\setminus D\) the morphism \(\rho\) is Zariski locally trivial with fibre \(\mathbb A^{N-2}\). Moreover, the fibre of \(\rho\) over each \(x_i\) is singular.
\end{lemma}

\begin{proof}
In the coordinates of \eqref{split}, the fibre over \(y\) is defined by the three equations \eqref{inc} in the \(N+1\) variables \((a^0,A,u)\).

For \(y\notin D\), we adapt the calculation in \cite[proof of Proposition~1.4]{KP}. Fix \(u,A\) and the \(a_j^0\)
with \(1\leq j\leq r-2\). The second equation prescribes \(a_{r-1}^0(y)\). Once \(a_{r-1}^0\) is chosen, the other two prescribe the value and first derivative of \(a_r^0\) at \(y\). These conditions are independent since \(K_X^{r-1}((r-2)D)\) is globally generated and \(K_X^r((r-1)D)\) is very ample, of degree at least \(2g+1\). Solving for three of the \(N+1\) coordinates gives \(\rho^{-1}(y)\simeq\mathbb A^{N-2}\). Locally on \(X\setminus D\) we can split the evaluation maps and trivialise their kernels and \(K_X(D)\), giving the required local trivialisation.

Let \(y=x_i\) and put \(B=A_i-u\Id\). Since \(P_a(x_i,T+u)=\det(T\Id-B)\), the first two equations are \(c_r(B)=c_{r-1}(B)=0\). Before imposing these two equations, we may use the entries of \(B\) as independent coordinates, since the trace condition determines \(u\) by
\[
                 ru=-\tr B-\sum_{j=1,\, j\ne i}^n\tr A_j .
\]

\begin{samepage}
A section of \(K_X^r((r-1)D)\) non-zero at \(x_i\) has a simple zero there when viewed as a section of \(K_X^r(rD)\). Adding a multiple of such a section to \(a_r\) varies \(a_r'(x_i)\) freely without changing the first two equations. The third equation therefore eliminates one of the \(N+1-r^2\) coordinates remaining after
fixing \(B\). Hence
\[
 \rho^{-1}(x_i)\simeq
 \{B\in\mathfrak{gl}_r(\CC)\mid c_{r-1}(B)=c_r(B)=0\}
                       \times\mathbb A^{N-r^2}.
\]
For \(r=2\), the first factor is a quadric cone.
\end{samepage}

Write \(c=(c_1,\ldots,c_r)\colon\mathfrak{gl}_r(\CC)\to\mathbb A^r\). By the proof of Lemma~\ref{image}, every fibre of \(c\) has dimension \(r^2-r\). Hence \(c^{-1}(\mathbb A^{r-2}\times\{(0,0)\})\) has
dimension \(r^2-2\), so \(\dim\rho^{-1}(x_i)=N-2\). At \(B=0\) the differential of \(c_r=(-1)^r\det\) vanishes. The tangent space to the fibre there has dimension at least \(N-1\), so the fibre is singular.

The companion matrices give a section of \(c\), so \(dc\) is surjective at each companion matrix and hence, by conjugation invariance, at every cyclic matrix (cf.~\cite[Theorem~9]{Ko}). For cyclic \(B\) the three equations \eqref{inc} thus have independent differentials in the fibre coordinates, so \(\rho\) is smooth there.
By the proof of Lemma~\ref{image}, the non-cyclic matrices have dimension at most \(r^2-3\). Since \(\rho\) is smooth over \(X\setminus D\), the product description above gives
\[
             \dim\text{Sing}(I)\leq (r^2-3)+(N-r^2)=N-3 .
\]

Every component of \(I\) has dimension at least \(N-1\) by \eqref{inc}. Since \(\dim\rho^{-1}(D)=N-2\), the irreducible open set \(\rho^{-1}(X\setminus D)\) is dense in \(I\), which is therefore irreducible of dimension \(N-1\). It is locally defined by three equations in a smooth variety of dimension \(N+2\), so it is a local complete intersection. As its singular locus has codimension at least two, \(I\) is normal \cite[Proposition II.8.23(b)]{Ha}.
\end{proof}

\begin{lemma}\label{birational}
The map \(p\colon I\to\Delta\) is birational, and \(\Delta\) is an irreducible hypersurface in \(\cB\). A general point \(b=(a,A)\) of \(\Delta\) lies outside the set \(Z\) of Lemma \ref{image}, and \(\Sigma_a\) has a unique singular point, which lies over \(X\setminus D\).
\end{lemma}

\begin{proof}
Since \(\Delta=p(I)\), it is irreducible by Lemma~\ref{incidence}. To prove birationality, we construct a spectral curve with a single node (cf. \cite[Remarks 1.3 and 1.7]{KP}). Fix \(y\in X\setminus D\). For \(r>2\), choose \(a_{r-2}\in H^0(X,K_X^{r-2}((r-2)D))\) non-zero at \(y\), which is possible since \(K_X\) is globally generated. Consider the spectral curve
\[
             \lambda^r+a_{r-2}\lambda^2+a_r=0.
\]
For \(r=2\) we omit the middle term. Take \(a_r\) to be a general section of \(K_X^r(rD-2y)\).

Since \(K_X^r(rD-2y)\) has degree \(r(2g-2+n)-2\geq 2g\), it is globally generated. Viewed as a section of \(K_X^r(rD)\), \(a_r\) therefore vanishes to order exactly two at \(y\). As \(a_r\) varies, the resulting linear system has no base points away from the fibre over \(y\). By Bertini, \(\Sigma_a\) is smooth there. Over \(y\) the only multiple root is \(0\), of multiplicity two. In a local coordinate \(z\) centred at \(y\), the quadratic part at \(q=(y,0)\) is \(c\lambda^2+e z^2\), where \(e\ne0\) and \(c=1\) for \(r=2\) or \(c=a_{r-2}(y)\ne0\) for \(r>2\). Thus \(q\) is a node and the only singular point of \(\Sigma_a\).

For each \(i\), let \(A_i\) be the companion matrix of \(P_a(x_i,T)\). Then \(b=(a,A)\in\Delta\). The partial derivatives in \eqref{inc} have independent linear parts at \(q\), so \(p^{-1}(b)\) is a single
reduced point.

Since \(p\) is proper, it is finite over an open neighbourhood \(V\subset\Delta\) of \(b\) \cite[Tag 02OH]{SP}. The fibre of \(p_*\cO_I\) at \(b\) is therefore \(H^0(p^{-1}(b),\cO)=\CC\), generated by \(1\). By Nakayama's
lemma, we may shrink \(V\) so that the natural homomorphism \(\cO_V\longrightarrow (p_*\cO_I)|_V\)
is surjective. It is injective since \(p\) is surjective and \(V\) is reduced. As \(p\) is finite over \(V\), this proves that \(p^{-1}(V)\to V\) is an isomorphism. In particular, \(p\) is birational.

It follows that \(\dim\Delta=\dim I=N-1\). Since \(\dim Z\leq N-3\) and \(\dim p(\rho^{-1}(D))\leq N-2\), a general point of \(\Delta\) avoids both sets. Its unique preimage under \(p\) lies over \(X\setminus D\).
\end{proof}

\begin{proposition}\label{critical}
The closures of the sets of critical values of \(F\) and \(\widehat F\) are \(\Delta\) and \(\Delta\times(\CC^*)^s\), respectively.
\end{proposition}

\begin{proof}
If \(\Sigma_a\) is smooth, it is connected by \eqref{direct} and hence integral. Every torsion-free sheaf of rank one on \(\Sigma_a\) is then a line bundle. By Lemma~\ref{image}, \(F\) is smooth at every point over \(b=(a,A)\), so all its critical values lie in \(\Delta\) (cf. \cite[\S2.2]{KP}).

Let \(b=(a,A)\) be a general point of \(\Delta\). We shall construct a critical point of \(F\) over \(b\). Let \(q=(y,u)\) be the unique singular point of \(\Sigma_a\). By Lemma~\ref{birational}, \(\Sigma_a\) is integral, \(y\notin D\)
and all the \(A_i\) are cyclic. Let \(\mathfrak m_q\) be the ideal sheaf of \(q\) and choose a line bundle \(L\) of degree \(d+\binom r2(2g-2+n)+1\) on \(\Sigma_a\). The torsion-free sheaf
\(\mathfrak m_q\otimes L\) has the degree specified in \eqref{degree} and is invertible over \(D\). As in Lemma \ref{image}, we obtain a point \(\xi=(E,\delta,\theta)\) of \(F^{-1}(b)\).

Choose a local coordinate \(z\) centred at \(y\) and a trivialisation of \(K_X(D)\) near \(y\). Since \(z\) and \(\lambda-u\) generate the maximal ideal of \(\mathcal O_{\Sigma_a,q}\), the spectral correspondence gives
\[
 \coker(u\Id-\theta(y))\simeq
       (\mathfrak m_q/\mathfrak m_q^2)\otimes L|_q .
\]
This space has dimension two since \(q\) is a singular point of a curve in a smooth surface. All cofactors of \(u\Id-\theta(y)\) therefore vanish.

With \(q=(y,u)\) fixed, the differential at \(b\) of the function \((a,A)\mapsto P_a(y,u)\) on \(\cB\) is
\begin{equation}\label{evalq}
       \ell_q(\dot a,\dot A)=\sum_{j=1}^r u^{r-j}\dot a_j(y).
\end{equation}
The linear form \(\ell_q\) is non-zero since we can vary \(a_r\) alone by a section of \(K_X^r((r-1)D)\) which does not vanish at \(y\). Pulling back the function \((a,A)\mapsto P_a(y,u)\) by \(F\) gives \(\det(u\Id-\theta(y))\), whose differential at \(\xi\) vanishes by the cofactor formula. Hence \(\ell_q\circ dF_\xi=0\), so \(\xi\) is a critical point of \(F\).

This proves that the closure of the set of critical values of \(F\) is \(\Delta\).

Finally, rescaling the framings leaves \(F\) unchanged. The last \(s\) coordinates of \(\widehat F\) are multiplied by the image of \((\lambda_i)\) under the homomorphism 
\begin{equation}\label{torusmap}  
(\CC^*)^n\longrightarrow(\CC^*)^s,\qquad
 (\lambda_i)\longmapsto
       \left(\prod_{i=1}^n\lambda_i^{r m_i^{(\alpha)}}\right)_{\alpha=1}^s .
\end{equation}
As the \(m^{(\alpha)}\) form a basis of \(\Lambda_D\), the exponent matrix has rank \(s\), so the homomorphism and its differential are surjective. Thus at every point \(\xi\) the image of \(d\widehat F_\xi\) contains every tangent direction of the torus. The critical loci of \(F\) and \(\widehat F\) coincide, and rescaling the framings of a critical point gives the whole torus over its image under \(F\).
\end{proof}

\section{Proof of the Torelli theorem}

Let
\[
 \Psi\colon\cM_X^{\mathrm{fr}}(D,r,d)\xrightarrow{\sim}\cM_{X'}^{\mathrm{fr}}(D',r',d')
\]
be an isomorphism as in Theorem~\ref{main}. Put \(T=(\CC^*)^s\) and \(T'=(\CC^*)^{s'}\), where \(s=\rk\Lambda_D\) and \(s'=\rk\Lambda_{D'}\). By functoriality of affinisation and
Theorem~\ref{aff}, \(\Psi\) induces an isomorphism
\[
 \widehat\psi\colon\cB\times T\xrightarrow{\sim}\cB'\times T',
 \qquad \widehat F'\circ\Psi=\widehat\psi\circ\widehat F .
\]
Differentiating this identity and applying Proposition~\ref{critical} gives \(\widehat\psi(\Delta\times T)=\Delta'\times T'\).

By Lemma~\ref{birational}, we have a dominant rational map
\[
 \gamma\colon\Delta\times T\dashrightarrow X,\qquad
                 (b,t)\longmapsto \rho(p^{-1}(b)).
\]
For general \(b=(a,A)\) this is the projection to \(X\) of the unique singular point of \(\Sigma_a\). Define \(\gamma'\) similarly.

Every rational map \(\varphi\colon\Delta\times T\dashrightarrow C\) to a smooth projective curve of positive genus factors uniquely through \(\gamma\) (cf.~\cite[\S4]{BGM2}). Indeed, by
Lemmas \ref{incidence} and~\ref{birational}, \(\Delta\times T\) is birational to \(X_0\times V\), where \(X_0\subset X\) is a non-empty open subset and \(V=\mathbb A^{N-2}\times T\subset\mathbb A^{N-2+s}\) is open. Under this identification \(\gamma\) is the first projection. For general \(x\in X_0\), take two distinct points of \(V\) at
which \(\varphi(x,-)\) is defined. The induced rational map on the line joining them in \(\mathbb A^{N-2+s}\) extends to a morphism \(\PP^1\to C\), which is constant by Riemann--Hurwitz. Fixing \(v\in V\) for which \(\varphi(x,v)\) is defined for general \(x\), we obtain a rational map \(h\colon X\dashrightarrow C\),
\(h(x)=\varphi(x,v)\), with \(\varphi=h\circ\gamma\). Uniqueness follows from the dominance of \(\gamma\).

Applying this to \(\gamma'\circ\widehat\psi\) and \(\gamma\circ\widehat\psi^{-1}\) gives rational maps
\(f\colon X\dashrightarrow X'\) and \(f'\colon X'\dashrightarrow X\) such that
\[
 \gamma'\circ\widehat\psi=f\circ\gamma,\qquad
 \gamma\circ\widehat\psi^{-1}=f'\circ\gamma'.
\]
By uniqueness, \(f\) and \(f'\) are inverses. They extend to isomorphisms since both curves are smooth and projective.

Let \(\Gamma\) be the closure of the graph of \(\gamma\) in
\(\Delta\times T\times X\). The morphism
\[
 I\times T\longrightarrow\Delta\times T\times X,\qquad
             (z,t)\longmapsto (p(z),t,\rho(z))
\]
is finite since \((p,\rho)\) is finite by \eqref{inc}, and is birational onto \(\Gamma\) by Lemma~\ref{birational}.
As \(I\) is normal by Lemma~\ref{incidence} and \(T\) is smooth, \(I\times T\) is the normalisation of \(\Gamma\).

Now \(\widehat\psi\times f\) identifies \(\Gamma\) with \(\Gamma'\) and hence induces an isomorphism \(I\times T\to I'\times T'\) over \(f\). The fibre over \(y\in X\) is \(\rho^{-1}(y)\times T\). Since \(T\) is smooth, this fibre is singular precisely when \(\rho^{-1}(y)\) is singular, that is, when \(y\in\supp(D)\) by Lemma \ref{incidence}.
Since both divisors are reduced, \(f(D)=D'\). In particular,
\(g=g'\) and \(n=n'\). Finally, by \eqref{moddim},
\[
 r^2=\frac{\dim\cM_X^{\mathrm{fr}}(D,r,d)}{2(g-1+n)}
    =\frac{\dim\cM_{X'}^{\mathrm{fr}}(D',r',d')}{2(g'-1+n')}=(r')^2,
\]
which gives \(r=r'\).\qed

\begin{remark}\label{semistable}
Theorem~\ref{main} also holds for the moduli spaces of semistable framed Higgs bundles. Indeed, \(F\) and the units of Lemma \ref{units} extend to the whole space. By the density of the stable locus and Theorem \ref{aff}, the affinisation is unchanged. Every triple with smooth spectral curve is stable. Hence any additional critical values lie in \(\Delta\times(\CC^*)^s\), which is already the closure of the set of critical values on the stable locus by Proposition \ref{critical}.
\end{remark}

\section*{Acknowledgements}

The authors are very grateful to the IoE cell of IIT Bombay for the SCPP (Seed Funding for Collaboration and Partnership Projects) scheme, Grant No.~RD/0526-IOE00I0-013, which funded this collaborative research. The second author also acknowledges partial support from project PID2021-124440NB-I00 funded by MICIU/AEI/10.13039/501100011033 and by ERDF, EU. The authors acknowledge the use of \mbox{ChatGPT 6.3} for bringing \cite{PS} to their attention and for assisting with the review of the manuscript.

\end{document}